\documentclass[11pt,a4paper]{article}
\usepackage[T1]{fontenc}
\usepackage[utf8]{inputenc}

\usepackage{amsmath,amssymb,amsthm,mathtools,lineno,tikz,authblk}
\usepackage{mathrsfs}
\usepackage{bm}
\usepackage{float}
\usepackage{pgfplots}
\pgfplotsset{compat=1.18}

\usepackage{enumitem}
\usepackage{booktabs}
\usepackage{geometry}
\usepackage{hyperref}

\hypersetup{
  colorlinks=true,
  linkcolor=blue,
  citecolor=blue,
  urlcolor=blue
}

\newtheorem{theorem}{Theorem}[section]

\newtheorem{lemma}[theorem]{Lemma}
\newtheorem{corollary}[theorem]{Corollary}
\newtheorem{remark}[theorem]{Remark}

\theoremstyle{definition}
\newtheorem{definition}[theorem]{Definition}

\renewcommand{\d}{\mathrm{d}}

\title{Quantitative Gauss--Kuzmin Estimates for $r$-Generalized Continued
Fractions via Sz\"usz and Wirsing Methods}

\author[1]{Alexandru Ionel Toma}
\affil[1]{Faculty of Applied Sciences, National University of Science and Technology POLITEHNICA Bucharest, Splaiul Independentei 313, 060042 Bucharest, Romania\\ 
e-mail: \href{mailto:toma.alexandru87@yahoo.com}{toma.alexandru87@yahoo.com}}

\author[2,3]{Gabriela Ileana Sebe\thanks{Corresponding author}}
\affil[2]{Faculty of Applied Sciences, National University of Science and Technology POLITEHNICA Bucharest, Splaiul Independentei 313, 060042 Bucharest, Romania}
\affil[3]{Gheorghe Mihoc-Caius Iacob Institute of Mathematical Statistics and Applied Mathematics of the Romanian Academy, Calea 13 Sept. 13, 050711 Bucharest, Romania\\ e-mail: \href{mailto:igsebe@yahoo.com}{igsebe@yahoo.com}}
\date{}

\begin{document}

\numberwithin{equation}{section}
%\linenumbers

\maketitle

\begin{abstract}
We obtain explicit exponential estimates for the Gauss--Kuzmin problem associated with the $r$-generalized continued fraction transformations, for $0 < r \le 1$. Two approaches are developed, based on the methods of Sz\"usz and Wirsing. The Sz\"usz approach provides a contraction coefficient in closed form, expressed through the Hurwitz zeta function, whereas the Wirsing approach uses a positive operator acting on derivatives and a comparison function constructed through an auxiliary parameter. This construction yields a second explicit contraction bound and, under a constant-sign condition on the derivative of the initial density, also leads to a two-sided estimate for the difference between the corresponding distribution functions. Both methods give geometric convergence estimates for normalized densities and distribution functions, with constants that can be evaluated for each parameter value. 
We also establish an analytic ordering of the two
contraction coefficients throughout the parameter range
considered, showing that the coefficient obtained by
the Wirsing method is strictly smaller than the one
obtained by the Sz\"usz method. Numerical computations
illustrate the difference between the two coefficients.
The bounds obtained are not claimed to coincide with
the optimal spectral rates.
\end{abstract}

\medskip


\medskip


\section{Introduction}
\label{sec:introduction}

For the regular continued fraction transformation, the
Gauss--Kuzmin problem concerns the convergence of the iterated
distributions of an absolutely continuous initial measure to the
invariant Gauss distribution. A central question is to obtain
quantitative estimates for this convergence. Among the classical
approaches, the methods developed by Sz\"usz and Wirsing are
particularly relevant to the present work; see
\cite{Szusz1961,Wirsing1974}. Their methods provide different ways
of controlling the action of the transfer operator and have
motivated further work on quantitative Gauss--Kuzmin estimates.
Related operator-theoretic aspects of continued fraction
algorithms are discussed in
\cite{Babenko1978,FlajoletVallee1998}.

The Sz\"usz method has been applied to several generalized
continued fraction algorithms. In particular,
\cite{LascuNicolae2017,LascuSebe2020Szusz} develop
Gauss--Kuzmin--L\'evy-type results for $\theta$-expansions
and R\'enyi-type continued fractions, respectively.
The Wirsing method has also been applied to generalized
continued fraction expansions. In
\cite{SebeLascu2020Rate}, it is used to obtain convergence
rate estimates for R\'enyi-type continued fractions,
while \cite{Sebe-2010} studies the convergence rate for
a continued fraction expansion related to Fibonacci-type
sequences, in the setting of Chan continued fractions.

The present paper deals with the $r$-generalized continued
fraction transformations introduced in
Section~\ref{sec:transformation}. The authors have also
investigated the metric theory of these transformations
in a separate manuscript currently under review.
The present paper develops a different approach to
the Gauss--Kuzmin problem, based on the classical
methods of Sz\"usz and Wirsing.

Our aim is to derive explicit contraction coefficients
and corresponding convergence estimates for normalized
densities and their distribution functions.

Although the $r$-generalized continued fraction transformations
are defined for all $r>0$, the present analysis is restricted
to $0<r\leq1$. In this range, the contraction coefficients
obtained by the two methods are strictly smaller than one.
The Sz\"usz method gives a coefficient in closed form involving
the Hurwitz zeta function. The Wirsing method requires a
different construction: we introduce a positive comparison
function determined by an auxiliary parameter and obtain the
coefficient as the maximum of an explicitly given function
on the unit interval. In both cases, the resulting estimates
give geometric convergence of the normalized densities in the
supremum norm and of their distribution functions. For
$r>1$, the bounds established here do not by themselves imply
contraction, and extending the present estimates to that range
requires further analysis.

The estimates apply to initial probability measures whose
normalized densities belong to $C^1([0,1])$. The Wirsing
method gives an additional two-sided estimate for the
distributional error when the derivative of the initial
normalized density is strictly positive throughout the
interval or strictly negative throughout it. This conclusion
follows from the positivity properties of the derivative
operator and does not require a separate spectral argument.

We also compare the contraction coefficients obtained by the two methods. In addition to their numerical comparison, we prove that the Wirsing coefficient is
strictly smaller than the Sz\"usz coefficient throughout the interval $0<r\leq1$. The comparison concerns the geometric factors. The constants multiplying these factors still depend differently on the initial density.
Consequently, the ordering of the contraction coefficients does not imply that the complete Wirsing estimate is smaller for every iteration number.

The transition probabilities associated with the inverse
branches define a random system with complete connections
(RSCC). Section~\ref{sec:rscc} recalls this probabilistic
interpretation and explains its relation to the normalized
transfer operator used in the analytic estimates.

The main convergence results are stated in
Theorems~\ref{thm:szusz-GK} and~\ref{thm:wirsing-GK}.
Section~\ref{sec:transformation} introduces the
transformation, its inverse branches, invariant measure,
and normalized transfer operator. Section~\ref{sec:szusz}
is devoted to the Sz\"usz method, while
Section~\ref{sec:wirsing} develops the Wirsing estimate
and its two-sided refinement. The comparison of the
contraction coefficients is given in
Section~\ref{sec:comparison}, and
Section~\ref{sec:rscc} discusses the associated
probabilistic structure. The paper ends with concluding
remarks in Section~\ref{sec:conclusion}.

\section{The \texorpdfstring{$r$}{r}-generalized continued fraction transformation}
\label{sec:transformation}

Throughout the paper, let $0<r\leq1$. We consider the map
\begin{equation}
\label{eq:Tr}
T_r(x)=\frac{1-x}{rx}-\left\lfloor\frac{1-x}{rx}\right\rfloor,
\qquad 0<x\leq1.
\end{equation}
Its inverse branches are
\begin{equation}
\label{eq:inverse-branches}
u_{r,i}(x)=\frac{1}{1+ir+rx},
\qquad i\in\mathbb N_0,
\end{equation}
where $\mathbb N_0=\{0,1,2,\ldots\}$. In particular,
\begin{equation}
\label{eq:inverse-derivative}
u_{r,i}'(x)=-\frac{r}{(1+ir+rx)^2}.
\end{equation}
For $0\leq x<1$, these branches satisfy
$T_r(u_{r,i}(x))=x$. At $x=1$ we use their continuous
extensions in the transfer-operator formulas; this endpoint
convention does not affect any of the measure-theoretic
identities below.
The corresponding digits are
\[
d_{n+1}(x)=\left\lfloor\frac{1-T_r^n(x)}{rT_r^n(x)}\right\rfloor,
\qquad n\geq0,
\]
and the expansion is
\begin{equation}
\label{eq:rGCF-expansion}
x=\cfrac{1}{1+d_1r+\cfrac{r}{1+d_2r+\cfrac{r}{1+d_3r+\ddots}}},
\qquad d_j\in\mathbb N_0.
\end{equation}
For $r=1$, this is the regular continued fraction expansion with
$d_j=a_j-1$.

The invariant probability measure is
\begin{equation}
\label{eq:invariant-measure}
\d G_r(x)=\kappa_r\frac{dx}{1+rx},
\qquad \kappa_r=\frac{r}{\log(1+r)},
\end{equation}
with distribution function and density
\begin{equation}
\label{eq:invariant-distribution}
G_r(x)=\frac{\log(1+rx)}{\log(1+r)}.
\end{equation}
Its density is
\begin{equation}
\label{eq:invariant-density}
G_r'(x)=\frac{\kappa_r}{1+rx}.
\end{equation}
In particular,
\begin{equation}
\label{eq:invariant-normalization}
\kappa_r\int_0^1\frac{\d x}{1+rx}=1.
\end{equation}

The transition probabilities associated with the inverse branches are
\begin{equation}
\label{eq:transition-probabilities}
P_{r,i}(x)=
\frac{r(1+rx)}{(1+ir+rx)(1+(i+1)r+rx)},
\qquad i\in\mathbb N_0.
\end{equation}
They satisfy
\begin{equation}
\label{eq:transition-telescoping}
P_{r,i}(x)=(1+rx)\left(\frac{1}{1+ir+rx}
-\frac{1}{1+(i+1)r+rx}\right),
\end{equation}
so that $\sum_{i\geq0}P_{r,i}(x)=1$ and, for $k\in\mathbb N_0$,
\begin{equation}
\label{eq:transition-tail}
\sum_{i=k}^{\infty}P_{r,i}(x)
=\frac{1+rx}{1+kr+rx}.
\end{equation}
We use the associated Markov operator
\begin{equation}
\label{eq:Ur}
(U_rf)(x)=\sum_{i=0}^{\infty}P_{r,i}(x)f(u_{r,i}(x)),
\qquad f\in C([0,1]).
\end{equation}
The series converges uniformly for every $f\in C([0,1])$, and
$U_r1=1$. The measure $G_r$ is invariant for $U_r$; equivalently,
\begin{equation}
\label{eq:invariance}
\int_0^1U_rf(x)\,\d G_r(x)=\int_0^1f(x)\,\d G_r(x),
\qquad f\in C([0,1]).
\end{equation}
The invariant measure in \eqref{eq:invariant-measure} was identified
in the original study of this continued-fraction family
\cite{Sanchez}. 
The transition probabilities and the associated
Perron--Frobenius operator provide the probabilistic
framework for the $r$-generalized continued fraction
system considered here.

Let $F_{r,0}$ be the distribution function of an absolutely continuous
probability measure, and let $F_{r,n}$ be the distribution function
of its image under $T_r^n$. We write the normalized densities as
\begin{equation}
\label{eq:normalized-density}
f_{r,n}(x)=(1+rx)F'_{r,n}(x).
\end{equation}
The initial normalization is therefore
\begin{equation}
\label{eq:initial-normalization}
\int_0^1\frac{f_{r,0}(x)}{1+rx}\,\d x=1.
\end{equation}
The Perron--Frobenius recurrence gives
\begin{equation}
\label{eq:Ur-iteration}
f_{r,n+1}=U_rf_{r,n},
\qquad
f_{r,n}=U_r^nf_{r,0}.
\end{equation}
The invariance of $G_r$ implies that the normalization is preserved.
The corresponding invariant normalized density is $\kappa_r$. Thus the
Gauss--Kuzmin problem considered here is the convergence of
$U_r^nf_{r,0}$ to $\kappa_r$. In the sequel we assume
\begin{equation}
\label{eq:initial-C1}
f_{r,0}\in C^1([0,1]).
\end{equation}

\section{The Sz\"usz approach}
\label{sec:szusz}

We adapt the derivative method of Sz\"usz \cite{Szusz1961}
to the present family of $r$-generalized continued fraction transformations.

We first derive a uniform derivative estimate for the operator
$U_r$ defined in \eqref{eq:Ur}. The justification of
termwise differentiation for functions in $C^1([0,1])$
will be given after the estimate has been obtained.
Differentiating the series in \eqref{eq:Ur}, we obtain
\[
(U_rf)'(x)
=
\sum_{i=0}^{\infty}
P'_{r,i}(x)f(u_{r,i}(x))
+
\sum_{i=0}^{\infty}
P_{r,i}(x)
f'(u_{r,i}(x))u'_{r,i}(x).
\]
From \eqref{eq:transition-probabilities}, we have
\begin{equation}
\label{eq:Pprime}
P'_{r,i}(x)
=
r^2
\left[
\frac{i}{(1+ir+rx)^2}
-
\frac{i+1}{(1+(i+1)r+rx)^2}
\right].
\end{equation}
Using \eqref{eq:Pprime} and reindexing the second part of the
resulting sum, we obtain
\[
\sum_{i=0}^{\infty}
P'_{r,i}(x)f(u_{r,i}(x))
=
\sum_{i=1}^{\infty}
\frac{ir^2}{(1+ir+rx)^2}
\bigl[
f(u_{r,i}(x))-f(u_{r,i-1}(x))
\bigr].
\]
Moreover,
\[
u_{r,i-1}(x)-u_{r,i}(x)
=
\frac{r}
{(1+(i-1)r+rx)(1+ir+rx)}.
\]
Hence, by the mean value theorem,
\[
\left|
f(u_{r,i}(x))-f(u_{r,i-1}(x))
\right|
\leq
\|f'\|_\infty
\frac{r}
{(1+(i-1)r+rx)(1+ir+rx)}.
\]
Together with
\[
|u'_{r,i}(x)|
=
\frac{r}{(1+ir+rx)^2},
\]
we obtain
\begin{equation}
\label{eq:Sz-differential-estimate}
\left|(U_rf)'(x)\right|
\leq
H_r(x)\|f'\|_\infty,
\end{equation}
where
\begin{equation}
\label{eq:H}
H_r(x)
=
\sum_{i=0}^{\infty}
\left[
\frac{(i+1)r^3}
{(1+(i+1)r+rx)^3(1+ir+rx)}
+
\frac{r^2(1+rx)}
{(1+ir+rx)^3(1+(i+1)r+rx)}
\right].
\end{equation}
We express this majorant in terms of the Hurwitz zeta function.
Put
\[
a=x+\frac1r.
\]
Then
\[
1+ir+rx=r(i+a),
\]
and \eqref{eq:H} becomes
\[
H_r(x)
=
\frac1r
\sum_{i=0}^{\infty}
\left[
\frac{i+1}{(i+a)(i+a+1)^3}
+
\frac{a}{(i+a)^3(i+a+1)}
\right].
\]
The summand admits the partial fraction decomposition
\[
\begin{aligned}
\frac{i+1}{(i+a)(i+a+1)^3}
+
\frac{a}{(i+a)^3(i+a+1)}
&=
\frac{a}{(i+a+1)^3}
-\frac{a}{(i+a)^2}
+\frac{a}{(i+a)^3}
\\
&\quad
+\frac{a-1}{(i+a+1)^2}
-\frac{1}{i+a+1}
+\frac{1}{i+a}.
\end{aligned}
\]
Summing over $i\geq0$, the last two terms telescope.
Using
\[
\zeta(s,a)=\sum_{i=0}^{\infty}\frac1{(i+a)^s},
\qquad s>1,\quad a>0,
\]
and the identity
\[
\zeta(s,a+1)=\zeta(s,a)-a^{-s},
\]
we obtain
\[
\sum_{i=0}^{\infty}
\left[
\frac{i+1}{(i+a)(i+a+1)^3}
+
\frac{a}{(i+a)^3(i+a+1)}
\right]
=
2a\zeta(3,a)-\zeta(2,a).
\]
Consequently,
\begin{equation}
\label{eq:H-Hurwitz}
H_r(x)
=
\frac1r
\left[
2a\zeta(3,a)-\zeta(2,a)
\right],
\qquad
a=x+\frac1r.
\end{equation}

For completeness, we now justify the termwise differentiation used
above. For fixed $r>0$ and $x\in[0,1]$, define
\[
q_x(t)
=
\frac{t}{(1+rt+rx)^2}.
\]
Then
\[
|q_x'(t)|
=
\frac{|1+rx-rt|}
{(1+rt+rx)^3}
\leq
\frac{1}{(1+rt+rx)^2}.
\]
By the mean value theorem,
\[
|P'_{r,i}(x)|
\leq
\frac{r^2}{(1+ir+rx)^2}
\leq
\frac{r^2}{(1+ir)^2},
\qquad i\geq1,
\]
uniformly for $x\in[0,1]$. Furthermore,
\[
P_{r,i}(x)|u'_{r,i}(x)|
\leq
\frac{r^2(1+r)}
{(1+ir)^3(1+(i+1)r)},
\]
which is $O(i^{-4})$ uniformly in $x$. Consequently,
\[
\sum_{i=1}^{\infty}
\sup_{x\in[0,1]}|P'_{r,i}(x)|
<\infty,
\qquad
\sum_{i=0}^{\infty}
\sup_{x\in[0,1]}
P_{r,i}(x)|u'_{r,i}(x)|
<\infty.
\]
The omitted term with index $i=0$ in the first series is a
single bounded term, since
\[
|P'_{r,0}(x)|
=
\frac{r^2}{(1+r+rx)^2}
\leq
\frac{r^2}{(1+r)^2}.
\]
The series defining $U_rf$ may therefore be differentiated
term by term for $f\in C^1([0,1])$.

We next determine the monotonicity of the function $H_r$.

\begin{lemma}
\label{lem:monotonicity-H}
For every $r>0$, the function $H_r$ is strictly decreasing
on $[0,1]$.
\end{lemma}

\begin{proof}
From \eqref{eq:H-Hurwitz} and
\[
\frac{\partial}{\partial a}\zeta(s,a)
=
-s\zeta(s+1,a),
\]
we obtain
\[
H_r'(x)
=
\frac2r
\left[
2\zeta(3,a)-3a\zeta(4,a)
\right],
\qquad
a=x+\frac1r.
\]
Thus, it remains to show that
\[
3a\zeta(4,a)>2\zeta(3,a).
\]
We first show that $a^2\zeta(3,a)$ is strictly decreasing.
Using the integral representation
\[
\zeta(3,a)
=
\frac12
\int_0^\infty
\frac{t^2e^{-at}}{1-e^{-t}}\,\d t
\]
and the substitution $u=at$, we obtain
\[
a^2\zeta(3,a)
=
\frac12
\int_0^\infty
\frac{u^2e^{-u}}
{a(1-e^{-u/a})}\,\d u.
\]
For fixed $u>0$, put
\[
D_u(a)
=
a(1-e^{-u/a}).
\]
Then
\[
D_u'(a)
=
1-
\left(1+\frac ua\right)e^{-u/a}.
\]
Since $e^v>1+v$ for $v>0$, we have
\[
\left(1+\frac ua\right)e^{-u/a}<1,
\]
and hence
\[
D_u'(a)>0.
\]
Thus the integrand above is strictly decreasing as a function
of $a$, and consequently $a^2\zeta(3,a)$ is strictly decreasing.
Differentiating gives
\[
2a\zeta(3,a)-3a^2\zeta(4,a)<0,
\]
or equivalently
\[
3a\zeta(4,a)>2\zeta(3,a).
\]
Therefore $H_r'(x)<0$ on $[0,1]$.
\end{proof}

Since $H_r$ is strictly decreasing, the uniform derivative
bound furnished by \eqref{eq:Sz-differential-estimate} is
obtained at $x=0$. We therefore define
\begin{equation}
\label{eq:eta-r}
\eta_r
=
H_r(0)
=
\frac2{r^2}
\zeta\left(3,\frac1r\right)
-
\frac1r
\zeta\left(2,\frac1r\right).
\end{equation}

\begin{lemma}
\label{lem:eta-contractivity}
For every $0<r\leq1$, the Sz\"usz coefficient
\[
\eta_r
=
\frac{2}{r^2}\zeta\!\left(3,\frac1r\right)
-
\frac1r\zeta\!\left(2,\frac1r\right)
\]
satisfies
\[
0<\eta_r<r.
\]
\end{lemma}

\begin{proof}
From the representation of the derivative majorant obtained above,
\[
\eta_r=H_r(0),
\]
where
\[
\eta_r=
\sum_{i=0}^{\infty}
\left[
\frac{(i+1)r^3}
{(1+(i+1)r)^3(1+ir)}
+
\frac{r^2}
{(1+ir)^3(1+(i+1)r)}
\right].
\]
All terms in this series are strictly positive, and hence
\[
\eta_r>0.
\]

For the upper bound, for every $i\geq0$ we have
\[
\begin{aligned}
&r\left[
\frac{1}{(1+ir)^2}
-
\frac{1}{(1+(i+1)r)^2}
\right]
\\
&\quad
-
\left[
\frac{(i+1)r^3}
{(1+(i+1)r)^3(1+ir)}
+
\frac{r^2}
{(1+ir)^3(1+(i+1)r)}
\right]
\\
&=
\frac{
r^2
\left[
i^3r^3
+2i^2r^3
+3i^2r^2
+ir^3
+2ir^2
+3ir
+1
\right]
}
{(1+ir)^3(1+(i+1)r)^3}
>0.
\end{aligned}
\]
Therefore,
\[
\begin{aligned}
\frac{(i+1)r^3}
{(1+(i+1)r)^3(1+ir)}
+
\frac{r^2}
{(1+ir)^3(1+(i+1)r)}
<
r\left[
\frac{1}{(1+ir)^2}
-
\frac{1}{(1+(i+1)r)^2}
\right].
\end{aligned}
\]
Summing over $i\geq0$ and using the telescoping structure gives
\[
\begin{aligned}
\eta_r
<
r\sum_{i=0}^{\infty}
\left[
\frac{1}{(1+ir)^2}
-
\frac{1}{(1+(i+1)r)^2}
\right]=r.
\end{aligned}
\]
Hence
\[
0<\eta_r<r.
\]
\end{proof}

We can now state the resulting Sz\"usz-type estimate.

\begin{theorem}[Sz\"usz-type Gauss--Kuzmin estimate]
\label{thm:szusz-GK}
Let $0<r\leq1$, and let $F_{r,0}$ be the distribution function
of an absolutely continuous probability measure on $[0,1]$
whose normalized density
\[
f_{r,0}(x)
=
(1+rx)F'_{r,0}(x)
\]
belongs to $C^1([0,1])$. Let $F_{r,n}$ be the distribution
function of the image measure under $T_r^n$, and let $f_{r,n}$
be the corresponding normalized density defined by
\eqref{eq:normalized-density}.

Then
\begin{equation}
\label{eq:szusz-density}
\left\|
f_{r,n}
-
\kappa_r
\right\|_\infty
\leq
C_{r,0}^{\mathrm{Sz}}\eta_r^n,
\end{equation}
where
\begin{equation}
\label{eq:Csz}
C_{r,0}^{\mathrm{Sz}}
=
\|f'_{r,0}\|_\infty
\end{equation}
and $\eta_r$ is given by \eqref{eq:eta-r}. By
Lemma~\ref{lem:eta-contractivity},
\[
0<\eta_r<r\leq1.
\]
Consequently,
\begin{equation}
\label{eq:szusz-GK}
\sup_{0\leq x\leq1}
|F_{r,n}(x)-G_r(x)|
\leq
\frac{\log(1+r)}{r}
C_{r,0}^{\mathrm{Sz}}\eta_r^n.
\end{equation}
\end{theorem}

\begin{proof}
Put
\[
h_{r,n}
=
f_{r,n}
-
\kappa_r.
\]
By \eqref{eq:Ur-iteration} and the fact that the constant
$\kappa_r$ is fixed by $U_r$,
\[
h_{r,n}
=
U_r^nh_{r,0}.
\]
By Lemma~\ref{lem:monotonicity-H}, the function $H_r$ is
strictly decreasing. Hence the derivative estimate
\eqref{eq:Sz-differential-estimate} gives
\[
\|h'_{r,n}\|_\infty
\leq
\eta_r^n
\|h'_{r,0}\|_\infty
=
C_{r,0}^{\mathrm{Sz}}\eta_r^n.
\]
Moreover, by the invariance relation \eqref{eq:invariance},
\[
\int_0^1 f_{r,n}(x)\,\d G_r(x)
=
\kappa_r
\]
for every $n$. Hence
\[
\int_0^1 h_{r,n}(x)\,\d G_r(x)=0.
\]
Since $h_{r,n}$ is continuous and $G_r$ has a strictly positive
density on $[0,1]$, there exists $\xi_n\in[0,1]$ such that
\[
h_{r,n}(\xi_n)=0.
\]
Therefore, for every $x\in[0,1]$,
\[
|h_{r,n}(x)|
=
\left|
\int_{\xi_n}^{x}h'_{r,n}(t)\,\d t
\right|
\leq
\|h'_{r,n}\|_\infty.
\]
This proves \eqref{eq:szusz-density}.

Finally, by \eqref{eq:normalized-density},
\[
F'_{r,n}(x)
=
\frac{f_{r,n}(x)}{1+rx},
\]
while by \eqref{eq:invariant-density},
\[
G_r'(x)
=
\frac{\kappa_r}{1+rx}.
\]
Consequently,
\[
F_{r,n}(x)-G_r(x)
=
\int_0^x
\frac{h_{r,n}(t)}{1+rt}\,\d t.
\]
Since
\[
\int_0^1\frac{\d t}{1+rt}
=
\frac{\log(1+r)}r,
\]
we obtain
\[
|F_{r,n}(x)-G_r(x)|
\leq
\frac{\log(1+r)}r
\|h_{r,n}\|_\infty,
\]
which gives \eqref{eq:szusz-GK}.
\end{proof}

\section{Wirsing's method}
\label{sec:wirsing}

We now apply a Wirsing-type method to the operator $U_r$.
The derivative of $U_r f$ can be represented through a
positive linear operator $V_r$ acting on $f'$. We use this
representation to construct a positive comparison function
for $V_r$, from which an explicit contraction coefficient
and a uniform estimate for the iterated densities follow.

\subsection{The derivative operator}

We use throughout this section the inverse branches,
transition probabilities and Markov operator introduced in
Section~\ref{sec:transformation}; see
\eqref{eq:inverse-branches},
\eqref{eq:transition-probabilities} and \eqref{eq:Ur}.

We introduce an auxiliary operator which describes the
derivative of $U_r$.

\begin{definition}
For $g\in C([0,1])$, define
\[
\begin{aligned}
(V_rg)(x)
={}&\sum_{i=1}^{\infty}
\frac{ir^2}{(1+ir+rx)^2}
\int_{u_{r,i}(x)}^{u_{r,i-1}(x)}g(t)\,\d t\\
&+\sum_{i=0}^{\infty}
\frac{r^2(1+rx)}
{(1+ir+rx)^3(1+(i+1)r+rx)}
g(u_{r,i}(x)).
\end{aligned}
\]
\end{definition}

For fixed $r>0$, the terms in the first series are uniformly
$O(i^{-3})$, while those in the second series are uniformly
$O(i^{-4})$. Hence both series converge uniformly on
$[0,1]$, and $V_rg$ is continuous. In particular, $V_r$
is a positive linear operator on $C([0,1])$.

The following identity is the starting point of our approach.

\begin{lemma}
\label{lem:wirsing-derivative}
For every $f\in C^1([0,1])$, we have
\[
(U_rf)'=-V_rf'.
\]
\end{lemma}

\begin{proof}
Differentiating the transition probabilities in
\eqref{eq:transition-probabilities}, we obtain
\[
P_{r,i}'(x)
=
r^2\left[
\frac{i}{(1+ir+rx)^2}
-
\frac{i+1}{(1+(i+1)r+rx)^2}
\right].
\]
The uniform majorants established in
Section~\ref{sec:szusz} justify termwise differentiation
of the series defining $U_rf$ for every
$f\in C^1([0,1])$. Thus,
\[
\begin{aligned}
(U_rf)'(x)
=\sum_{i=0}^{\infty}
P_{r,i}'(x)f(u_{r,i}(x))+\sum_{i=0}^{\infty}
P_{r,i}(x)u_{r,i}'(x)f'(u_{r,i}(x)).
\end{aligned}
\]

We now apply summation by parts to the first series.
For every $N\geq0$, its partial sum can be written as
\[
\begin{aligned}
\sum_{i=0}^{N}P_{r,i}'(x)f(u_{r,i}(x))
={}&-\sum_{i=1}^{N}
\frac{ir^2}{(1+ir+rx)^2}
\bigl[f(u_{r,i-1}(x))-f(u_{r,i}(x))\bigr]\\
&-\frac{(N+1)r^2}
{(1+(N+1)r+rx)^2}f(u_{r,N}(x)).
\end{aligned}
\]
The last term tends to zero uniformly in $x$, since $f$
is bounded and
\[
\frac{(N+1)r^2}
{(1+(N+1)r+rx)^2}=O(N^{-1}).
\]
Therefore,
\[
\begin{aligned}
\sum_{i=0}^{\infty}P_{r,i}'(x)f(u_{r,i}(x))
=
-\sum_{i=1}^{\infty}
\frac{ir^2}{(1+ir+rx)^2}
\bigl[f(u_{r,i-1}(x))-f(u_{r,i}(x))\bigr].
\end{aligned}
\]
Since the inverse branches are decreasing, we have
\[
f(u_{r,i-1}(x))-f(u_{r,i}(x))
=
\int_{u_{r,i}(x)}^{u_{r,i-1}(x)}f'(t)\,\d t.
\]
Furthermore, the second series in the differentiated
expression is
\[
\begin{aligned}
&\sum_{i=0}^{\infty}
P_{r,i}(x)u_{r,i}'(x)f'(u_{r,i}(x))\\
&\quad=
-\sum_{i=0}^{\infty}
\frac{r^2(1+rx)}
{(1+ir+rx)^3(1+(i+1)r+rx)}
f'(u_{r,i}(x)).
\end{aligned}
\]
Combining these two expressions gives
\[
\begin{aligned}
(U_rf)'(x)
={}&-\sum_{i=1}^{\infty}
\frac{ir^2}{(1+ir+rx)^2}
\int_{u_{r,i}(x)}^{u_{r,i-1}(x)}f'(t)\,\d t\\
&-\sum_{i=0}^{\infty}
\frac{r^2(1+rx)}
{(1+ir+rx)^3(1+(i+1)r+rx)}
f'(u_{r,i}(x)).
\end{aligned}
\]
This is precisely the asserted identity.
\end{proof}

By iteration, Lemma~\ref{lem:wirsing-derivative} yields
\begin{equation}
\label{eq:wirsing-iterated-derivative}
f_{r,n}'=(-1)^nV_r^nf_{r,0}',
\qquad n\geq0,
\end{equation}
where we use the notation introduced in
\eqref{eq:Ur-iteration}.

\subsection{An auxiliary function and a contraction estimate}

We next construct a positive function adapted to the operator
$V_r$. For $r\in(0,1]$ and $t>1$, put
\[
h_{r,t}(x)=\frac{1}{rx+t}
\]
and
\[
g_{r,t}(x)=
\frac{x[2+(t+r-1)x]}
{[1+(t-1)x][1+(t+r-1)x]}.
\]

\begin{lemma}
\label{lem:wirsing-auxiliary}
For $r\in(0,1]$ and $t>1$, we have
\[
U_rg_{r,t}=h_{r,t}.
\]
Moreover,
\[
g_{r,t}'(x)=
\frac{2+2(t+r-1)x+r(t+r-1)x^2}
{[1+(t-1)x]^2[1+(t+r-1)x]^2}>0
\]
and
\[
V_rg_{r,t}'(x)=\frac{r}{(rx+t)^2}.
\]
\end{lemma}

\begin{proof}
A direct substitution of \eqref{eq:inverse-branches}
and \eqref{eq:transition-probabilities} into the definition
of $U_r$ gives
\[
\begin{aligned}
&P_{r,i}(x)g_{r,t}(u_{r,i}(x))\\
&\quad=(1+rx)\left[
\frac{1}
{(1+ir+rx)(t+ir+rx)}
-
\frac{1}
{(1+(i+1)r+rx)(t+(i+1)r+rx)}
\right].
\end{aligned}
\]
Consequently, the series defining $U_rg_{r,t}$ is
telescoping, and
\[
\begin{aligned}
(U_rg_{r,t})(x)
={}&(1+rx)\sum_{i=0}^{\infty}
\frac{1}{(1+ir+rx)(t+ir+rx)}\\
&-(1+rx)\sum_{i=0}^{\infty}
\frac{1}{(1+(i+1)r+rx)(t+(i+1)r+rx)}\\
={}&\frac{1+rx}{(1+rx)(t+rx)}
=\frac{1}{t+rx}.
\end{aligned}
\]
Here we used the fact that the second term in the
telescoping sum tends to zero as $i\to\infty$.
Thus $U_rg_{r,t}=h_{r,t}$.

The formula for $g_{r,t}'$ follows by direct
differentiation. Its numerator and denominator are strictly
positive on $[0,1]$, so $g_{r,t}'>0$.

Finally, differentiating $U_rg_{r,t}=h_{r,t}$ and applying
Lemma~\ref{lem:wirsing-derivative}, we get
\[
-V_rg_{r,t}'(x)
=h_{r,t}'(x)
=-\frac{r}{(rx+t)^2},
\]
which proves the last identity.
\end{proof}

We choose the parameter $t$ so that the values at the
endpoints of the ratio
\[
R_{r,t}(x):=
\frac{V_rg_{r,t}'(x)}{g_{r,t}'(x)}
\]
coincide. By Lemma~\ref{lem:wirsing-auxiliary},
\[
R_{r,t}(x)=
\frac{r[1+(t-1)x]^2[1+(t+r-1)x]^2}
{(rx+t)^2[2+2(t+r-1)x+r(t+r-1)x^2]}.
\]
In particular,
\[
R_{r,t}(0)=\frac{r}{2t^2},
\qquad
R_{r,t}(1)=
\frac{rt^2}{(r+2)t+r(r+1)}.
\]
Thus the endpoint values agree if and only if
\[
2t^4=(r+2)t+r(r+1).
\]

\begin{lemma}
\label{lem:wirsing-balancing-parameter}
For every $r\in(0,1]$, the equation
\begin{equation}
\label{eq:wirsing-balancing-equation}
2t^4-(r+2)t-r(r+1)=0
\end{equation}
has a unique solution $t=t_r$ in $(1,4/3)$.
\end{lemma}

\begin{proof}
Let
\[
P_r(t)=2t^4-(r+2)t-r(r+1).
\]
We have
\[
P_r(1)=-r(r+2)<0
\]
and
\[
P_r(4/3)=\frac{296}{81}-\frac73r-r^2
\geq\frac{26}{81}>0,
\]
because $0<r\leq1$. Furthermore,
\[
P_r'(t)=8t^3-(r+2)>0
\qquad (t\geq1).
\]
Hence $P_r$ has exactly one zero in $(1,4/3)$.
\end{proof}

\begin{remark}
We shall also use the bound
\[
1<t_r<1+r.
\]
Indeed, the function $P_r$ introduced in the
proof of Lemma~\ref{lem:wirsing-balancing-parameter}
is strictly increasing on $[1,\infty)$.
Moreover,
\[
P_r(1)=-r(r+2)<0
\]
and
\[
P_r(1+r)=2r(r+1)^2(r+2)>0.
\]
The asserted bound follows from the uniqueness
of the zero of $P_r$.
\end{remark}

For the rest of this section, we write
\[
\beta_r=t_r+r-1
\]
and define
\[
\varphi_r(x):=g_{r,t_r}'(x)
=
\frac{2+2\beta_rx+r\beta_rx^2}
{[1+(t_r-1)x]^2[1+\beta_rx]^2}.
\]
In particular, $\varphi_r$ is strictly positive and
continuous on $[0,1]$. By Lemma~\ref{lem:wirsing-auxiliary},
\[
V_r\varphi_r(x)=R_r(x)\varphi_r(x),
\]
where
\begin{equation}
\label{eq:wirsing-R}
R_r(x)=
\frac{r[1+(t_r-1)x]^2[1+\beta_rx]^2}
{(rx+t_r)^2[2+2\beta_rx+r\beta_rx^2]}.
\end{equation}

\begin{lemma}
\label{lem:wirsing-contraction}
For every $r\in(0,1]$ and every $x\in[0,1]$,
\[
0<R_r(x)<r.
\]
Consequently, if
\[
v_r:=\min_{x\in[0,1]}R_r(x),
\qquad
w_r:=\max_{x\in[0,1]}R_r(x),
\]
then
\begin{equation}
\label{eq:wirsing-vw}
0<v_r\leq w_r<r\leq1.
\end{equation}
Moreover, for every integer $n\geq0$,
\begin{equation}
\label{eq:wirsing-V-phi}
v_r^n\varphi_r(x)
\leq V_r^n\varphi_r(x)
\leq w_r^n\varphi_r(x).
\end{equation}
\end{lemma}

\begin{proof}
The positivity of $R_r$ follows immediately from
\eqref{eq:wirsing-R}. Since $1<t_r<4/3$ and $0<r\leq1$,
we have
\[
0<\beta_r=t_r+r-1<\frac43,
\qquad
0<t_r-1<\frac13.
\]
In particular,
\[
\beta_r(t_r-1)<\frac49<1.
\]
It follows that, for $x\in[0,1]$,
\[
\begin{aligned}
2+2\beta_rx+r\beta_rx^2-(1+\beta_rx)^2 = 1-\beta_r(t_r-1)x^2>0.
\end{aligned}
\]
We also have
\[
rx+t_r-[1+(t_r-1)x]
=(t_r-1)(1-x)+rx\geq0.
\]
Combining these inequalities gives
\[
[1+(t_r-1)x]^2[1+\beta_rx]^2
<
(rx+t_r)^2[2+2\beta_rx+r\beta_rx^2],
\]
and therefore $R_r(x)<r$.

Since $R_r$ is continuous and strictly positive on the
compact interval $[0,1]$, its minimum and maximum satisfy
\eqref{eq:wirsing-vw}. Finally,
\[
v_r\varphi_r\leq V_r\varphi_r\leq w_r\varphi_r.
\]
The positivity of $V_r$ allows us to iterate these
inequalities, which yields \eqref{eq:wirsing-V-phi}.
\end{proof}

\subsection{The Gauss--Kuzmin estimate}

We can now state the main consequence of the preceding
construction.

\begin{theorem}
\label{thm:wirsing-GK}
Let $r\in(0,1]$, and let $f_{r,0}\in C^1([0,1])$ be a
nonnegative initial density satisfying
\[
\int_0^1\frac{f_{r,0}(x)}{1+rx}\,\d x=1.
\]
Set
\[
f_{r,n}=U_r^nf_{r,0},
\qquad n\geq0,
\]
and let
\[
C_{r,0}^{\mathrm{Wi}}
:=
\left\|\frac{f_{r,0}'}{\varphi_r}\right\|_\infty.
\]
Then, for every $n\geq0$,
\begin{equation}
\label{eq:wirsing-density-estimate}
\|f_{r,n}-\kappa_r\|_\infty
\leq
C_{r,0}^{\mathrm{Wi}}I_rw_r^n,
\end{equation}
where
\begin{equation}
\label{eq:wirsing-I}
I_r:=\int_0^1\varphi_r(x)\,\d x
=\frac{t_r+r+1}{t_r(t_r+r)}.
\end{equation}
Consequently,
\begin{equation}
\label{eq:wirsing-CDF-estimate}
\sup_{x\in[0,1]}|F_{r,n}(x)-G_r(x)|
\leq
\frac{\log(1+r)}{r}
C_{r,0}^{\mathrm{Wi}}I_rw_r^n.
\end{equation}
\end{theorem}

\begin{proof}
By the definition of $C_{r,0}^{\mathrm{Wi}}$,
\[
|f_{r,0}'(x)|
\leq C_{r,0}^{\mathrm{Wi}}\varphi_r(x).
\]
Using \eqref{eq:wirsing-iterated-derivative}, the positivity
of $V_r$, and \eqref{eq:wirsing-V-phi}, we obtain
\[
\begin{aligned}
|f_{r,n}'(x)|
&\leq C_{r,0}^{\mathrm{Wi}}V_r^n\varphi_r(x)\\
&\leq C_{r,0}^{\mathrm{Wi}}w_r^n\varphi_r(x).
\end{aligned}
\]
Therefore,
\[
\operatorname{osc}(f_{r,n})
\leq\int_0^1|f_{r,n}'(x)|\,\d x
\leq C_{r,0}^{\mathrm{Wi}}w_r^n I_r.
\]
By the invariance relation \eqref{eq:invariance} and the
normalization of the initial density, we have
\[
\int_0^1\frac{f_{r,n}(x)}{1+rx}\,\d x=1.
\]
The normalization is also satisfied by the constant
function $\kappa_r$, in view of
\eqref{eq:invariant-normalization}. 
Thus
the weighted mean of $f_{r,n}$, with respect to the
strictly positive weight $(1+rx)^{-1}$, is $\kappa_r$.
It follows that $\kappa_r$ lies between the minimum and
maximum of $f_{r,n}$ on $[0,1]$. Consequently,
\[
\|f_{r,n}-\kappa_r\|_\infty
\leq\operatorname{osc}(f_{r,n}),
\]
which proves \eqref{eq:wirsing-density-estimate}.

To obtain \eqref{eq:wirsing-I}, recall that
$\varphi_r=g_{r,t_r}'$. Hence
\[
I_r=g_{r,t_r}(1)-g_{r,t_r}(0)
=\frac{t_r+r+1}{t_r(t_r+r)}.
\]

Finally, by \eqref{eq:normalized-density} and
\eqref{eq:invariant-density},
\[
F_{r,n}(x)-G_r(x)
=
\int_0^x
\frac{f_{r,n}(t)-\kappa_r}{1+rt}\,\d t.
\]
Consequently,
\[
\begin{aligned}
|F_{r,n}(x)-G_r(x)|
&\leq
\|f_{r,n}-\kappa_r\|_\infty
\int_0^x\frac{\d t}{1+rt}\\
&\leq
\frac{\log(1+r)}{r}
C_{r,0}^{\mathrm{Wi}}I_rw_r^n,
\end{aligned}
\]
and the proof is complete.
\end{proof}

\subsection{A bilateral estimate}

Under an additional sign condition on the derivative of the initial normalized density, the preceding argument also yields a two-sided estimate for the distributional
error.

\begin{corollary}
\label{cor:wirsing-bilateral}
Assume the hypotheses of Theorem~\ref{thm:wirsing-GK} and
suppose, in addition, that either
\[
f_{r,0}'(x)>0\quad\text{for all }x\in[0,1],
\]
or
\[
f_{r,0}'(x)<0\quad\text{for all }x\in[0,1].
\]
Define
\[
a_{r,0}:=
\min_{x\in[0,1]}
\frac{\varphi_r(x)}{|f_{r,0}'(x)|},
\qquad
b_{r,0}:=
\max_{x\in[0,1]}
\frac{\varphi_r(x)}{|f_{r,0}'(x)|}.
\]
Then $0<a_{r,0}\leq b_{r,0}<\infty$, and
\[
\begin{aligned}
C_{r,0}^{-}v_r^nG_r(x)(1-G_r(x))
\leq
|F_{r,n}(x)-G_r(x)|
\leq
C_{r,0}^{+}w_r^nG_r(x)(1-G_r(x)),
\end{aligned}
\]
for every $x\in[0,1]$ and $n\geq0$, where
\[
C_{r,0}^{-}
=
\frac{1}{2\kappa_r^2b_{r,0}}
\min_{x\in[0,1]}[(1+rx)\varphi_r(x)]
\]
and
\[
C_{r,0}^{+}
=
\frac{1}{2\kappa_r^2a_{r,0}}
\max_{x\in[0,1]}[(1+rx)\varphi_r(x)].
\]
\end{corollary}

\begin{proof}
By the definitions of $a_{r,0}$ and $b_{r,0}$,
\[
\frac{1}{b_{r,0}}\varphi_r
\leq |f_{r,0}'|
\leq \frac{1}{a_{r,0}}\varphi_r.
\]
Since $V_r$ is positive and $f_{r,0}'$ has a constant
strict sign, \eqref{eq:wirsing-iterated-derivative} and
\eqref{eq:wirsing-V-phi} imply
\[
\frac{v_r^n}{b_{r,0}}\varphi_r(x)
\leq |f_{r,n}'(x)|
\leq
\frac{w_r^n}{a_{r,0}}\varphi_r(x).
\]
In particular, $f_{r,n}'$ has a constant sign on $[0,1]$.

Introduce the change of variables
\(
z=G_r(x)
\)
and define
\[
d_n(z):=F_{r,n}(G_r^{-1}(z))-z,
\qquad z\in[0,1].
\]
Since both distribution functions vanish at $0$ and
equal $1$ at $1$, we have
\[
d_n(0)=d_n(1)=0.
\]
Differentiating with respect to $z$, and using
\eqref{eq:invariant-density}, gives
\[
d_n'(z)=\frac{f_{r,n}(x)}{\kappa_r}-1
\]
and
\[
d_n''(z)=
\frac{1+rx}{\kappa_r^2}f_{r,n}'(x),
\qquad x=G_r^{-1}(z).
\]
Thus $d_n''$ has a constant strict sign.

For a twice continuously differentiable function $d$
satisfying $d(0)=d(1)=0$, the Green representation is
\[
d(z)=-\int_0^1K(z,s)d''(s)\,\d s,
\]
where
\[
K(z,s)=
\begin{cases}
s(1-z),&0\leq s\leq z,\\
z(1-s),&z\leq s\leq1.
\end{cases}
\]
In particular,
\[
K(z,s)\geq0,
\qquad
\int_0^1K(z,s)\,\d s=\frac{z(1-z)}2.
\]
Since $d_n''$ has a constant sign, we obtain
\[
\begin{aligned}
|d_n(z)|
&\geq
\frac{v_r^n}{2\kappa_r^2b_{r,0}}
\min_{x\in[0,1]}[(1+rx)\varphi_r(x)]
z(1-z)
\end{aligned}
\]
and
\[
\begin{aligned}
|d_n(z)|
&\leq
\frac{w_r^n}{2\kappa_r^2a_{r,0}}
\max_{x\in[0,1]}[(1+rx)\varphi_r(x)]
z(1-z).
\end{aligned}
\]
Recalling that $z=G_r(x)$ and
$d_n(z)=F_{r,n}(x)-G_r(x)$, we obtain the asserted
bilateral estimate.
\end{proof}

\subsection{Numerical illustration}

For selected values of $r$, the balancing parameter $t_r$
is obtained by solving \eqref{eq:wirsing-balancing-equation}.
The endpoint values of $R_r$ coincide and are given by
\[
R_r(0)=R_r(1)=\frac{r}{2t_r^2}.
\]
The interior points $\widehat{x}_r$ in
Table~\ref{tab:wirsing-numerical-values} are numerically
determined maximizers of $R_r$. The table is included for
illustration. The preceding estimates require only the existence of the extrema \(v_r\) and \(w_r\), not explicit formulas for their locations.

\begin{table}[H]
\centering
\small
\caption{Numerical values of the balancing parameter $t_r$,
the common endpoint value $R_r(0)=R_r(1)$, and the value
of $R_r$ at a numerically determined interior maximizer.}
\label{tab:wirsing-numerical-values}
\begin{tabular}{c c c c c}
\toprule
$r$ & $t_r$ & $R_r(0)=R_r(1)$
& $\widehat{x}_r$ & $R_r(\widehat{x}_r)$\\
\midrule
$0.1$ & $1.033288916453$ & $0.046830248508$
& $0.481394873704$ & $0.046898863415$\\
$0.2$ & $1.066345549041$ & $0.087943567460$
& $0.464323376195$ & $0.088400460684$\\
$0.5$ & $1.162862548132$ & $0.184877151661$
& $0.420578577796$ & $0.189236194276$\\
$1.0$ & $1.312659754674$ & $0.290178788933$
& $0.365511469967$ & $0.307954814360$\\
\bottomrule
\end{tabular}
\end{table}

\section{Comparison of the Sz\"usz and Wirsing approaches}
\label{sec:comparison}

The two preceding sections provide explicit exponential
estimates for the iterated densities and their distribution
functions. We now compare the contraction coefficients
obtained by the two methods. The comparison is first made
at the level of the geometric factors. The dependence of
the complete estimates on the initial density is also
taken into account.

\subsection{The two convergence estimates}

The Sz\"usz method gives
\[
\|f_{r,n}-\kappa_r\|_\infty
\leq C_{r,0}^{\mathrm{Sz}}\eta_r^n,
\qquad
C_{r,0}^{\mathrm{Sz}}=\|f'_{r,0}\|_\infty,
\]
where $0<\eta_r<1$. Consequently,
\[
\sup_{x\in[0,1]}|F_{r,n}(x)-G_r(x)|
\leq
\frac{\log(1+r)}{r}
C_{r,0}^{\mathrm{Sz}}\eta_r^n.
\]

The Wirsing method yields
\[
\|f_{r,n}-\kappa_r\|_\infty
\leq C_{r,0}^{\mathrm{Wi}}I_rw_r^n,
\]
where
\[
C_{r,0}^{\mathrm{Wi}}
=
\left\|\frac{f'_{r,0}}{\varphi_r}\right\|_\infty,
\qquad
I_r=\int_0^1\varphi_r(x)\,\mathrm{d}x.
\]
The corresponding estimate for the distribution
functions is
\[
\sup_{x\in[0,1]}|F_{r,n}(x)-G_r(x)|
\leq
\frac{\log(1+r)}{r}
C_{r,0}^{\mathrm{Wi}}I_rw_r^n.
\]

Thus, the comparison of the two methods reduces
initially to the comparison of $\eta_r$ and $w_r$.
However, the constants multiplying the geometric factors
are different and depend on the initial density.
Therefore, a smaller contraction coefficient does not
by itself imply a smaller error bound for every $n$.

\subsection{Ordering of the contraction coefficients}

We now establish an analytic comparison of the two
contraction coefficients. The proof is based on the
intermediate bound $r/2$, which separates the
coefficients obtained by the two methods.

\begin{theorem}
\label{thm:ordering-coefficients}
For every $0<r\leq1$, the constants $v_r$, $w_r$,
and $\eta_r$ satisfy
\[
0<v_r\leq w_r<\frac r2<\eta_r<r\leq1.
\]
In particular,
\[
w_r<\eta_r.
\]
\end{theorem}

\begin{proof}
We first prove that
\[
\eta_r>\frac r2.
\]
By the integral representation of the Hurwitz zeta
function, followed by the substitution $t=ru$, we have
\[
\frac{\eta_r}{r}
=
\int_0^\infty
\frac{(u^2-u)e^{-u}}{1-e^{-ru}}\,\d u.
\]
For $z>0$, put
\[
g(z)=\frac{1}{1-e^{-z}}-\frac1z.
\]
Since
\[
\int_0^\infty (u-1)e^{-u}\,\d u=0,
\]
the preceding identity becomes
\[
\frac{\eta_r}{r}
=
\int_0^\infty
(u^2-u)e^{-u}g(ru)\,\d u.
\]
Moreover,
\[
g'(z)
=
\frac1{z^2}
-\frac{1}{4\sinh^2(z/2)}>0,
\]
because $2\sinh(z/2)>z$ for $z>0$. Thus $g$ is
strictly increasing. It follows that
\[
(u^2-u)\bigl(g(ru)-g(r)\bigr)>0
\]
for $u\ne1$. Consequently,
\[
\begin{aligned}
\frac{\eta_r}{r}
&>
g(r)\int_0^\infty (u^2-u)e^{-u}\,\d u\\
&=g(r).
\end{aligned}
\]
Finally, the inequality
\[
\coth(z/2)>\frac2z,\qquad z>0,
\]
gives
\[
g(z)=\frac12+\frac12\coth(z/2)-\frac1z
>\frac12.
\]
Hence
\[
\eta_r>\frac r2.
\]

We next prove that
\[
w_r<\frac r2.
\]
Recall that
\[
w_r=\max_{x\in[0,1]}R_r(x),
\]
where
\[
R_r(x)=
\frac{r[1+(t_r-1)x]^2[1+\beta_rx]^2}
{(t_r+rx)^2[2+2\beta_rx+r\beta_rx^2]},
\qquad
\beta_r=t_r+r-1.
\]
For brevity, write $t=t_r$ and $\beta=t+r-1$.
The inequality $R_r(x)<r/2$ is equivalent to
\[
D_r(x)>0,
\]
where
\[
\begin{aligned}
D_r(x)
={}&(t+rx)^2(2+2\beta x+r\beta x^2)\\
&-2[1+(t-1)x]^2(1+\beta x)^2.
\end{aligned}
\]
We express this polynomial in the Bernstein basis
of degree four:
\[
D_r(x)=
\sum_{k=0}^4
b_k\binom4k x^k(1-x)^{4-k}.
\]
A direct calculation gives
\[
\begin{aligned}
b_0&=2(t-1)(t+1),\\
b_1&=\frac12\left[
r(t^2+2t-2)+t(t-1)(t+4)
\right],\\
b_2&=\frac{t(r+t-1)(rt+4r+6t)}6,\\
b_3&=\frac{r+t}{2}
\left[
r^2(t+1)+r(t^2+t+1)-t(t-1)
\right],\\
b_4&=(r+t)^2(r+2t)(r-t+1).
\end{aligned}
\]
By the bound $1<t_r<1+r$ established in
Section~\ref{sec:wirsing}, all these coefficients
are strictly positive. Indeed, this is immediate
for $b_0,b_1,b_2$ and $b_4$. For $b_3$, we use
$t-1<r$ and obtain
\[
t(t-1)<rt<r(t^2+t+1),
\]
so the expression in square brackets is positive
as well.

Since every Bernstein basis function
$\binom4k x^k(1-x)^{4-k}$ is nonnegative on
$[0,1]$, we conclude that
\[
D_r(x)>0,\qquad x\in[0,1].
\]
Therefore,
\[
R_r(x)<\frac r2,\qquad x\in[0,1].
\]
The continuity of $R_r$ and the compactness of
$[0,1]$ imply
\[
w_r=\max_{x\in[0,1]}R_r(x)<\frac r2.
\]

Combining this estimate with \eqref{eq:wirsing-vw}
and the bound $\eta_r<r$ established in
Section~\ref{sec:szusz}, we obtain
\[
0<v_r\leq w_r<\frac r2<\eta_r<r\leq1.
\]
This completes the proof.
\end{proof}

\subsection{Numerical comparison of the contraction coefficients}

Theorem~\ref{thm:ordering-coefficients} establishes
the strict ordering of the two contraction coefficients
for the whole parameter interval. We now examine
numerically the size of the difference between them
at selected parameter values.

The contraction coefficient obtained by the Sz\"usz
method is
\[
\eta_r=
\frac{2}{r^2}\zeta\left(3,\frac1r\right)
-\frac1r\zeta\left(2,\frac1r\right),
\]
where \(\zeta(s,a)\) denotes the Hurwitz zeta function.
On the other hand, the Wirsing coefficient is
\[
w_r=\max_{x\in[0,1]}R_r(x),
\]
where \(R_r\) is the function introduced in
Section~\ref{sec:wirsing}.

\begin{figure}[H]
\centering
\begin{tikzpicture}
\begin{axis}[
    width=0.82\textwidth,
    height=8cm,
    xlabel={$r$},
    ylabel={Contraction coefficient},
    xmin=0.05,
    xmax=1.05,
    ymin=0,
    ymax=0.82,
    xtick={0.1,0.2,0.3,0.4,0.5,0.6,0.7,0.8,0.9,1.0},
    ytick={0,0.1,...,0.8},
    grid=major,
    legend style={
        at={(0.97,0.97)},
        anchor=north east,
        font=\small
    },
    tick label style={font=\small},
    label style={font=\small},
]

% Szusz coefficient
\addplot[
    color=red,
    thick,
    solid,
]
coordinates {
    (0.1,0.053320)
    (0.2,0.113129)
    (0.3,0.179010)
    (0.4,0.250381)
    (0.5,0.326587)
    (0.6,0.406976)
    (0.7,0.490939)
    (0.8,0.577932)
    (0.9,0.667481)
    (1.0,0.759180)
};
\addlegendentry{Sz\"usz: $\eta_r$}

% Wirsing upper coefficient
\addplot[
    color=blue,
    thick,
    solid,
]
coordinates {
    (0.1,0.046899)
    (0.2,0.088400)
    (0.3,0.125485)
    (0.4,0.158903)
    (0.5,0.189236)
    (0.6,0.216944)
    (0.7,0.242397)
    (0.8,0.265892)
    (0.9,0.287677)
    (1.0,0.307955)
};
\addlegendentry{Wirsing (upper): $w_r$}

% Wirsing lower coefficient
\addplot[
    color=green!60!black,
    thick,
    dashed,
]
coordinates {
    (0.1,0.046830)
    (0.2,0.087944)
    (0.3,0.124189)
    (0.4,0.156295)
    (0.5,0.184877)
    (0.6,0.210448)
    (0.7,0.233435)
    (0.8,0.254195)
    (0.9,0.273026)
    (1.0,0.290179)
};
\addlegendentry{Wirsing (lower): $v_r$}

\end{axis}
\end{tikzpicture}
\caption{Numerical comparison of the Sz\"usz
coefficient $\eta_r$ and the upper and lower
Wirsing coefficients $w_r$ and $v_r$,
respectively, for ten equally spaced values
of the parameter $r$.}
\label{fig:rates-comparison}
\end{figure}
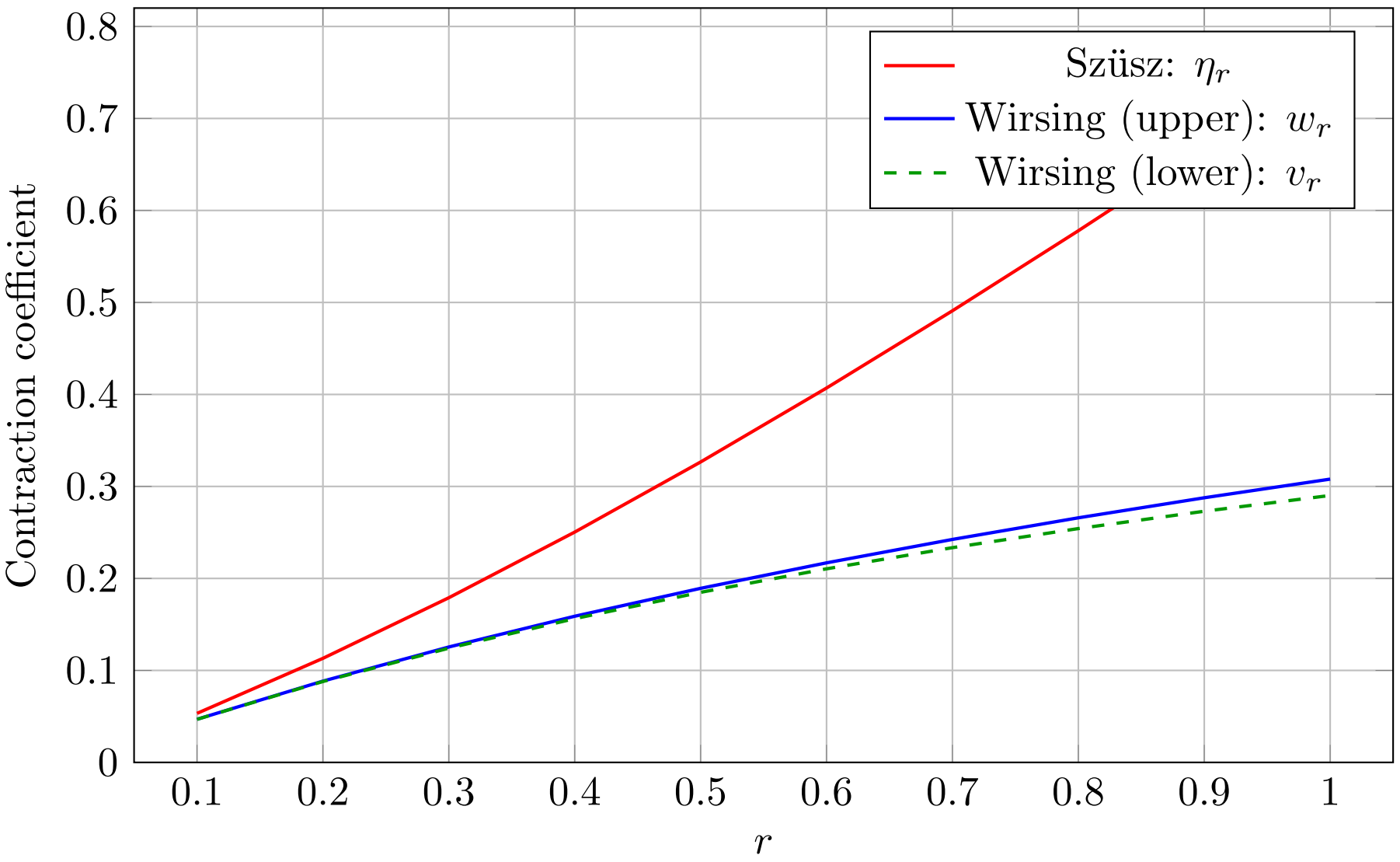

To illustrate the dependence of the three contraction
coefficients on the parameter $r$, we computed their
values at ten equally spaced points in $(0,1]$.
For each fixed $r$, the Wirsing coefficients $v_r$
and $w_r$ are obtained by minimizing and maximizing
the function $R_r$ on $[0,1]$, respectively.
The numerical results are reported in
Table~\ref{tab:rates-comparison} and displayed in
Figure~\ref{fig:rates-comparison}.

\begin{table}[H]
\centering
\caption{Numerical comparison of the contraction
coefficients obtained by the Sz\"usz and Wirsing
methods.}
\label{tab:rates-comparison}
\begin{tabular}{ccccc}
\toprule
$r$ & $\eta_r$ & $v_r$ & $w_r$ &
$1-w_r/\eta_r$\\
\midrule
$0.1$ & $0.053320$ & $0.046830$ & $0.046899$ & $12.04\%$\\
$0.2$ & $0.113129$ & $0.087944$ & $0.088400$ & $21.86\%$\\
$0.3$ & $0.179010$ & $0.124189$ & $0.125485$ & $29.90\%$\\
$0.4$ & $0.250381$ & $0.156295$ & $0.158903$ & $36.54\%$\\
$0.5$ & $0.326587$ & $0.184877$ & $0.189236$ & $42.06\%$\\
$0.6$ & $0.406976$ & $0.210448$ & $0.216944$ & $46.69\%$\\
$0.7$ & $0.490939$ & $0.233435$ & $0.242397$ & $50.63\%$\\
$0.8$ & $0.577932$ & $0.254195$ & $0.265892$ & $53.99\%$\\
$0.9$ & $0.667481$ & $0.273026$ & $0.287677$ & $56.90\%$\\
$1.0$ & $0.759180$ & $0.290179$ & $0.307955$ & $59.44\%$\\
\bottomrule
\end{tabular}
\end{table}

The numerical values illustrate the strict ordering
proved in Theorem~\ref{thm:ordering-coefficients}.
The relative reduction of the Wirsing coefficient
with respect to the Sz\"usz coefficient increases
across the selected parameter values. At $r=1$,
the reduction is approximately $59.44\%$.

A graphical comparison of the three contraction
coefficients is given in Figure~\ref{fig:rates-comparison}.

The numerical results illustrate the increasing
separation between the Wirsing upper coefficient
and the Sz\"usz coefficient as $r$ increases.
The relative reduction of $w_r$ with respect to
$\eta_r$ rises from approximately $12.04\%$ at
$r=0.1$ to $59.44\%$ at $r=1$.
These computations illustrate the ordering proved in Theorem~\ref{thm:ordering-coefficients}.

\subsection{Comparison with the classical case}

For $r=1$, the transformation reduces to the classical
Gauss map. The classical Gauss--Kuzmin--Wirsing constant \cite{Wirsing1974}
is approximately
\[
\lambda_{\mathrm W}\approx 0.3036630029.
\]
For comparison, our Wirsing estimate gives
\[
w_1\approx 0.3079548144.
\]

The two constants have different meanings.
The number $\lambda_{\mathrm W}$ is the dominant
spectral constant associated with the classical
Gauss--Kuzmin operator, whereas $w_1$ is an upper
bound obtained from the particular comparison function
constructed in Section~\ref{sec:wirsing}.
Thus, $w_1$ is not intended to reproduce the optimal
spectral rate. The numerical difference indicates
that the present comparison function does not attain
the classical spectral constant when $r=1$.

\section{The RSCC interpretation}
\label{sec:rscc}

The transition probabilities $P_{r,i}(x)$ and inverse branches
$u_{r,i}(x)$ define a random system with complete connections
(RSCC) associated with the $r$-generalized continued fraction
transformation; see Iosifescu and Grigorescu~\cite{IosifescuGrigorescu}.
The state space is $[0,1]$, and the alphabet is $\mathbb N_0$.
Given the current state $x$, the next symbol $i$ is selected
with probability $P_{r,i}(x)$, and the new state is
$u_{r,i}(x)$.

The state space is $[0,1]$, and the alphabet is $\mathbb N_0$.
Given the current state $x$, the next symbol $i$ is selected
with probability $P_{r,i}(x)$, and the new state is
$u_{r,i}(x)$. Thus, the associated Markov operator is
\[
(U_rf)(x)
=
\sum_{i=0}^{\infty}
P_{r,i}(x)f(u_{r,i}(x)),
\]
which coincides with the operator introduced in
\eqref{eq:Ur}. Its stationary probability measure is
$G_r$, as follows from the invariance relation
\eqref{eq:invariance}.

The RSCC interpretation provides the probabilistic
framework for the transfer operator considered in this
paper. The quantitative estimates established in
Sections~\ref{sec:szusz} and~\ref{sec:wirsing}, however,
are obtained directly from the derivative estimates for
$U_r$ and the positive-operator comparison argument,
respectively.

\section{Concluding remarks}
\label{sec:conclusion}

We have established explicit exponential Gauss--Kuzmin
estimates for the $r$-generalized continued fraction
transformations in the parameter range $0<r\leq1$.
The estimates are obtained by two different methods:
the derivative approach of Sz\"usz and a positive-operator
approach of Wirsing. Both yield geometric convergence
of the normalized densities in the supremum norm and
of the corresponding distribution functions for initial
normalized densities in $C^1([0,1])$.

The Sz\"usz method gives the contraction coefficient
$\eta_r$, expressed in terms of the Hurwitz zeta function.
The Wirsing method gives lower and upper contraction
coefficients $v_r$ and $w_r$, respectively, through
a positive comparison function associated with the
derivative operator. We have shown that
\[
0<v_r\le w_r<\frac{r}{2}<\eta_r<r\leq1.
\]
Thus, both methods provide explicit contraction
estimates throughout the considered parameter range,
and the Wirsing coefficient is strictly smaller than
the Sz\"usz coefficient.

The numerical comparison carried out in
Section~\ref{sec:comparison} illustrates this strict
ordering at selected parameter values. In particular,
the relative reduction of the Wirsing coefficient
with respect to the Sz\"usz coefficient increases
across the values considered. The comparison of the
complete estimates, however, must also take into
account their respective initial-data constants.
Consequently, the ordering of the contraction
coefficients does not necessarily imply that the
Wirsing estimate gives a smaller error for every
iteration number.

The Wirsing method provides an additional two-sided
estimate for the difference between the distribution
functions when the derivative of the initial normalized
density is strictly positive throughout $[0,1]$ or
strictly negative throughout this interval. This
strengthens the upper convergence estimate under
a specific condition on the initial density, without
identifying an optimal asymptotic convergence rate.

The restriction $0<r\leq1$ is imposed by the
contraction bounds obtained here. Although the
transformation and its associated RSCC are defined
for all $r>0$, the estimates established in this
paper do not guarantee contraction when $r>1$.
Extending the present analysis to that range remains
an open problem.

The construction of alternative positive comparison
functions, with the aim of obtaining sharper Wirsing
estimates, also remains a possible direction for
further work.

\section*{Statements and Declarations}

\noindent\textbf{Funding.}
No funding was received for conducting this study.

\medskip
\noindent\textbf{Competing Interests.}
The authors have no competing interests to declare
that are relevant to the content of this article.

\medskip
\noindent\textbf{Data Availability.}
Data sharing is not applicable to this article as
no datasets were generated or analysed during
the current study.

\noindent\textbf{Author Contributions}
Both authors contributed equally to the conceptualization, development of the mathematical methods, analysis of the results, and preparation of the manuscript. Both authors read and approved the final version of the manuscript.


\begin{thebibliography}{99}

\bibitem{Babenko1978}
K.~I. Babenko,
On a problem of Gauss,
\emph{Soviet Math. Dokl.} 19 (1978), no.~1, 136--140.

\bibitem{FlajoletVallee1998}
P. Flajolet and B. Vall\'ee,
Continued fraction algorithms, functional operators, and structure constants,
\emph{Theoret. Comput. Sci.} 194 (1998), no.~1--2, 1--34.
DOI:
\href{https://doi.org/10.1016/S0304-3975(97)00123-0}
{10.1016/S0304-3975(97)00123-0}.

\bibitem{IosifescuGrigorescu}
M. Iosifescu and S. Grigorescu,
\emph{Dependence with Complete Connections and Its Applications},
Cambridge Tracts in Mathematics, Vol.~96,
Cambridge University Press, Cambridge, 1990;
reprinted with corrections and additions, 2009.


\bibitem{LascuNicolae2017}
D. Lascu and F. Nicolae,
A Gauss--Kuzmin-type theorem for $\theta$-expansions,
\emph{Publ. Math. Debrecen} 91 (2017), no.~3--4, 281--295.
DOI:
\href{https://doi.org/10.5486/PMD.2017.7543}
{10.5486/PMD.2017.7543}.

\bibitem{Sanchez}
J.~F. S\'anchez, J.~L.~S. Codes, J.~B.~S. Sep\'ulveda and W. Trutschnig,
\emph{Generalized Notions of Continued Fractions: Ergodicity and
Number Theoretic Applications}, CRC Press, 2023.


\bibitem{LascuSebe2020Szusz}
D. Lascu and G.~I. Sebe,
A Gauss--Kuzmin--L\'evy theorem for R\'enyi-type continued fractions,
\emph{Acta Arith.} 193 (2020), no.~3, 283--292.
DOI:
\href{https://doi.org/10.4064/aa181009-18-2}
{10.4064/aa181009-18-2}.


\bibitem{Sebe-2010}
G.~I. Sebe,
Convergence rate for a continued fraction expansion related to
Fibonacci type sequences,
\emph{Tokyo J. Math.} 33 (2010), no.~2, 487--497.
DOI: \href{https://doi.org/10.3836/tjm/1296483483}{10.3836/tjm/1296483483}


\bibitem{SebeLascu2020Rate}
G.~I. Sebe and D. Lascu,
Convergence rate for R\'enyi-type continued fraction expansions,
\emph{Period. Math. Hungar.} 81 (2020), no.~2, 239--249.
DOI:
\href{https://doi.org/10.1007/s10998-020-00325-2}
{10.1007/s10998-020-00325-2}.



\bibitem{Szusz1961}
P. Sz\"usz,
\"Uber einen Kusminschen Satz,
\emph{Acta Math. Acad. Sci. Hungar.} 12 (1961), 447--453.
DOI:
\href{https://doi.org/10.1007/BF02023927}
{10.1007/BF02023927}.

\bibitem{Wirsing1974}
E. Wirsing,
On the theorem of Gauss--Kusmin--L\'evy and a Frobenius-type theorem
for function spaces,
\emph{Acta Arith.} 24 (1974), no.~5, 507--528.
DOI:
\href{https://doi.org/10.4064/aa-24-5-507-528}
{10.4064/aa-24-5-507-528}.

\end{thebibliography}
\end{document}